\documentclass[11pt,reqno]{amsart}

\usepackage{fourier}
\usepackage{fullpage}

\usepackage{amsmath,amsfonts,amssymb,mathrsfs}
\usepackage{graphicx,extpfeil}

\usepackage{indentfirst, latexsym,  enumerate}
\usepackage{float}
\usepackage{epsfig,subfigure}

\usepackage{hyperref}
\usepackage{graphicx,colortbl}

\usepackage{caption}
\usepackage{bm}
\usepackage{bbm}
\usepackage{esint}

\title{Improved Assouad embeddings for doubling subsets of Hilbert space}

\author[Ryoo]{Seung-Yeon Ryoo}
\address[Seung-Yeon Ryoo]{Hausdorff Center for Mathematics,
	\newline University of Bonn
	Endenicher Allee 60
	53115 Bonn, Germany}
\email{sryoo@uni-bonn.de}

\newtheorem{theorem}{Theorem}
\newtheorem{lemma}[theorem]{Lemma}

\newtheorem{conjecture}[theorem]{Conjecture}

\newcommand{\f}{\phi}

\begin{document}
%%%%%%%%%%%%%%%%
\allowdisplaybreaks

\date{\today}

\thanks{
Acknowledgments:
I am grateful to Professor Robert Young for pointing out an error in an earlier unpublished version of the manuscript.
I thank Professors Alan Chang, Sylvester Erikkson--Bique, Assaf Naor, and Raanan Schul for helpful discussions. This work was supported by an AMS--Simons Travel Grant.
}

\begin{abstract}
In this short note, we develop a sharpened Assouad embedding theorem for doubling subsets of Hilbert space. Namely, for $\varepsilon\in (0,\frac 12)$, the $(1-\varepsilon)$-snowflake of a $K$-doubling subset of Hilbert space embeds $O(\frac{K^{18}}{\varepsilon^{1/2+\theta}})$-bilipschitzly into a Euclidean space of dimension $K^7+O(\frac{\log K}{\theta})$, where $\theta\in (0,1)$ is a free parameter.
\end{abstract}
\maketitle \centerline{\date}

%\tableofcontents
A metric space $(\mathcal{M},d_\mathcal{M})$ is said to be \emph{doubling} if there is an integer $K\ge 2$ such that for any $x\in \mathcal{M}$ and $r>0$ there exist $y_1,\cdots,y_K\in \mathcal{M}$ such that
\[
B_r(x)\coloneqq \{z\in \mathcal{M}:d_\mathcal{M}(z,x)<r\}\subseteq \bigcup_{i=1}^K B_{r/2}(y_i),
\]
in which case we also say $(\mathcal{M},d_\mathcal{M})$ is \emph{$K$-doubling} if we want to stress the constant $K$.

A map between metric spaces $f:(\mathcal{M},d_\mathcal{M})\to (\mathcal{N},d_\mathcal{N})$ is said to be \emph{bilipschitz} if there are constants $C>0$ and $D\ge 1$ such that
\[
C d_\mathcal{M}(p,q)\le d_\mathcal{N}(f(p),f(q))\le CD d_\mathcal{M}(p,q),\quad \forall p,q\in \mathcal{M},
\]
in which case we also say that $f$ is $D$-bilipschitz.

Doubling metric spaces may fail to bilipschitzly embed into any Euclidean space, e.g., any map from the Heisenberg group $\mathbb{H}^3$ into any Euclidean space $\mathbb{R}^d$ fails to be bilipschitz \cite{pansu1989metriques,semmes1996nonexistence}.

Instead, Assouad \cite{assouad1983plongements} showed bilipschitz embedding is possible after forming a certain deformation of the space, namely taking a proper snowflake of the space. Here, for $\varepsilon \in (0,1)$, the $(1-\varepsilon)$-snowflake of the metric space $(\mathcal{M},d_\mathcal{M})$ is the metric space $(\mathcal{M},d_\mathcal{M}^{1-\varepsilon})$. The precise statement of Assouad's embedding theorem is as follows.

\begin{theorem}[Assouad's embedding theorem \cite{assouad1983plongements}]
Let $(\mathcal{M},d_\mathcal{M})$ be a $K$-doubling metric space. Then for each $\varepsilon\in (0,\frac 12)$, there are constants $C_{K}>0$ and $d_{K,\varepsilon}\in \mathbb{Z}_{>0}$ such that the $(1-\varepsilon)$-snowflake, $(\mathcal{M},d_\mathcal{M}^{1-\varepsilon})$, embeds $\frac{C_{K}}{\sqrt{\varepsilon}}$-bilipschitzly into $\mathbb{R}^{d_{K,\varepsilon}}$. More explicitly, there is a map $f_\varepsilon:\mathcal{M}\to \mathbb{R}^{d_{K,\varepsilon}}$ such that
\[
d_{\mathcal{M}}(p,q)^{1-\varepsilon} \le |f_\varepsilon(p)-f_\varepsilon(q)|\le \frac{C_{K}}{\sqrt{\varepsilon}}d_{\mathcal{M}}(p,q)^{1-\varepsilon},\quad \forall p,q\in \mathcal{M}.
\]
\end{theorem}

How sharp is Assouad's embedding theorem? For a fixed $K$, the distortion $\frac{1}{\sqrt{\varepsilon}}$ is necessary in the case of the Heisenberg group \cite[Section 4]{naor2012assouad}. However, upon sacrificing the distortion, the dimension can be sharpened: Naor and Neiman \cite{naor2012assouad} showed the following variant of Assouad's embedding theorem with worse distortion but better codomain dimension.

\begin{theorem}[{\cite[Theorem 1.2]{naor2012assouad}}]\label{thm:naor-neiman}
	There is a universal constant $C\ge 1$ such that, for any $K$-doubling metric space $(\mathcal{M},d_\mathcal{M})$, $\varepsilon \in (0,\frac 12)$, and $\delta\in (0,1)$, the snowflake $(\mathcal{M},d_{\mathcal{M}}^{1-\varepsilon})$ embeds $O\left(\left(\frac{\log K}{\varepsilon}\right)^{1+\theta}\right)$-bilipschitzly into a Euclidean space of dimension $O\left(\frac{\log K}{\theta}\right)$. More explicitly, there exists a a map $f_{\varepsilon,\theta}:\mathcal{M}\to \mathbb{R}^{O\left(\frac{\log K}{\theta}\right)}$ with the following property:
	\[
	d_\mathcal{M}(p,q)^{1-\varepsilon}\le|f_{\varepsilon,\theta}(p)-f_{\varepsilon,\theta}(q)|\le C \left(\frac{\log K}{\varepsilon}\right)^{1+\theta}d_\mathcal{M}(p,q)^{1-\varepsilon},\quad \forall p,q\in \mathcal{M}.
	\]
\end{theorem}

Naor and Ren \cite{naor2026threshold} conjectured the following sharp form of the Assouad embedding theorem.

\begin{conjecture}[{\cite[Conjecture 14]{naor2026threshold}}]
For every integer $K\ge 2$ and every $\varepsilon\in (0,1)$, the $(1-\varepsilon)$-snowflake of any $K$-doubling metric space embeds $O\left(\frac{(\log K)^{1-\varepsilon}}{\sqrt{\varepsilon}}\right)$-bilipschitzly into a Euclidean space of dimension $O\left(\frac{\log K}{1-\varepsilon}\right)$.
\end{conjecture}

In the special case when the metric space is a subset of Hilbert space, we prove the following theorem.

\begin{theorem}\label{thm:main}
Let $X\subset \ell_2$ be a $K$-doubling subset. Then for all $\varepsilon\in (0,\frac 12)$ and $\theta\in (0,1)$ there is a $O(\frac{K^{18}}{\varepsilon^{1/2+\theta}})$-bilipschitz embedding of the $(1-\varepsilon)$-snowflake of $X$ with its induced distance from $\ell_2$ into $\mathbb{R}^d$ with $d=K^7+O(\frac{\log K}{\theta})$. More explicitly, there is a universal constant $C>0$ and a map $f_{\varepsilon,\theta}:X\to \mathbb{R}^d$ such that
\[
|p-q|^{1-\varepsilon}\le |f_{\varepsilon,\theta}(p)-\f_{\varepsilon,\theta}(q)|\le \frac{CK^{12}}{\varepsilon^{1/2+\theta}} |p-q|^{1-\varepsilon},\quad \forall p,q\in X.
\]
\end{theorem}

We remark that it has been proven by Bartal, Recht, and Schulman \cite{bartal2011dimensionality} that, for $0<\varepsilon,\delta<1$, the $(1-\varepsilon)$-snowflake of a $K$-doubling subset of Hilbert space embeds $(1+\delta)$-bilipschitzly into a Euclidean space of dimension $O\left(\frac{\log(1/\delta)\delta^{-3}\log K}{\varepsilon}\left(\log\log K + \frac{\log(1/\delta)}{\varepsilon}\right)\right)$. In general the Lang--Plaut problem \cite{lang2001bilipschitz} is false, i.e., there is a doubling subset of Hilbert space that fails to embed bilipschitzly into Euclidean space \cite{OAI:A-doubling-Hilbert-subset-with-no-finite-dimensional-bi-Lipschitz-embedding-September-25-2026}.

For the rest of the paper, we prove Theorem \ref{thm:main}.

For $r>0$, a subset $Y\subseteq X$ is said to be \emph{$r$-separated} if for every distinct $y_1,y_2\in X$ we have $|y_1-y_2|\ge r$. For any $x\in X$ and $m\ge 0$, we have $\operatorname{card}(Y \cap B_{2^mr}(x))\le K^{m+1}$. A subset $N\subseteq X$ is said to be an \emph{$r$-net} if it is $r$-separated and $X\subseteq \bigcup_{n\in N}B_r(n)$. The existence of an $r$-net is guaranteed by Zorn's lemma, by taking an $r$-separated set that is maximal with respect to inclusion.

By \cite[Lemme 4.9]{assouad1983plongements}, it is enough to construct embeddings for finite subsets of $X$. Subsets of $X$ may have a larger doubling constant than $X$ (but no larger than $K^2$), but they still satisfy the separated cardinality condition above, namely that the number of $r$-separated points in that subset in a ball of radius $2^mr$ centered at a point in that subset is  at most $K^{m+1}$. So, from now on, we assume $X$ is finite with this separated cardinality condition. We may further assume $X\subset \mathbb{R}^n$ for some very large $n$ depending on $X$, by taking the linear span of $X$. By scaling, assume $\operatorname{diam}X<1$.

For a subset $Y\subset \mathbb{R}^n$ denote by $N_r(Y)$ the open $r$-neighborhood of $Y$ in $\mathbb{R}^n$: $N_r(Y)=\bigcup_{y\in Y}B_r(y)$.

We first prove the following key iterative lemma, from which Theorem \ref{thm:main} will follow.
\begin{lemma}\label{lem:iterative}
	There is a universal constant $C>10$ such that the following is true.
Let $X\subset \mathbb{R}^n$ be a finite subset such that for any $r$-separated $Y\subseteq X$, $x\in X$, and $m\ge 0$, we have $\operatorname{card}(Y\cap B_{2^mr}(x))\le K^{m+1}$. Suppose the free parameters $A\ge 8$, $d\in \mathbb{N}$, $\varepsilon_0\in (0,\frac 18)$, $M\ge CK^6$ are such that
\begin{equation}\label{eq:dim-cond}
d-K^7\ge \frac{1+\log K(4+\log_2 (MA)+\log_2(1/\varepsilon_0))}{\log(1/8\varepsilon_0)}.
\end{equation}
Let $\psi:N_A(X)\to \mathbb{R}^d$ be a $C^2$-map such that
\begin{equation}\label{eq:iter-1}
\|\nabla \psi(x)\|_F\le M,\quad \forall x\in N_A(X),
\end{equation}
where $\left\|\nabla \psi(x)\right\|_F\coloneqq \left(\operatorname{tr}(\nabla\psi(x)^T \nabla\psi(x))\right)^{1/2}$ is the Frobenius norm, and there is some $\varepsilon_1\in (0,1]$ such that
\begin{equation}\label{eq:iter-2}
\|\nabla^2\psi(x)\|_{\mathbb{R}^n\times \mathbb{R}^n\to \mathbb{R}^d}\le \varepsilon_1,\quad \forall x\in N_A(X),
\end{equation}
where
\[
\left\|\nabla^2\psi(x)\right\|_{\mathbb{R}^n\times \mathbb{R}^n\to \mathbb{R}^d}\coloneqq \sup_{v,w\in \mathbb{R}^n,|v|,|w|\le 1}\left|\sum_{i,j=1}^n v_iw_j \partial_i\partial_j\psi(x)\right|.
\]
Then there is a map $\phi:N_1(X)\to \mathbb{R}^d$ such that
\begin{equation}\label{eq:deterministic}
|\phi(x)|\le K^6,\quad |\operatorname{tr}(\nabla\psi(x)^T \nabla \phi(x))|\le CK^6 \varepsilon_1,\quad \|\nabla \phi(x)\|_F \le CK^6,\quad \|\nabla^2\phi(x)\|_{\mathbb{R}^n\times \mathbb{R}^n\to \mathbb{R}^d}\le CK^6,\qquad \forall x\in N_1(X)
\end{equation}
and
\begin{equation}\label{eq:random}
|(\psi+\phi)(p)-(\psi+\phi)(q)|\ge \varepsilon_0\quad \mathrm{whenever}~p,q\in X \mathrm{~with~}1\le |p-q|\le A.
\end{equation}
\end{lemma}
\begin{proof}
Let $N$ be a $\frac 18$-net of $X$. Take $x_0\in N$, and enumerate $N\cap B_8(x_0)=\{x_0,x_1,\cdots, x_m\}$, where $m\le K^7-1$. Consider the composition of two maps
\[
L_{x_0}:\mathbb{R}^n\stackrel{\operatorname{proj}_{x_0}}{\to} x_0+\operatorname{span}\{x_i-x_0\}_{i=1,\cdots, m}\to \mathbb{R}^{K^7-1}
\]
where the first map $\operatorname{proj}_{x_0}$ is orthogonal projection and the second map is an affine isometry sending $x_0\mapsto 0$.

Take a nonincreasing $C^2$-function $\alpha:\mathbb{R}\to [0,1]$ with $\alpha=1$ on $(-\infty,1/8]$ and $\alpha=0$ on $[1/4,\infty)$, and define the $C^2$-function $\tilde{\eta}:\mathbb{R}^{K^7-1}\to [0,1]$ by $\tilde{\eta}(x)=\alpha(|x|)$. The function $\tilde{\eta}$ is supported on $B_{1/4}$ in $\mathbb{R}^{K^7-1}$, equal to 1 on $\overline{B_{1/8}}$, with derivative bounds
\[
|\nabla \tilde\eta(x)|,\|\nabla^2 \tilde\eta(x)\|_{op}\le C,\quad \forall x\in \mathbb{R}^{K^7-1}
\]
for some universal constant $C$.

Define $\eta_{x_0}:N_1(X) \to [0,1]$ by
\[
\eta_{x_0}\coloneqq
\begin{cases}
\tilde\eta\circ L_{x_0}&\mathrm{on}~B_4(x_0)\cap N_1(X),\\
0&\mathrm{on}~ N_1(X)\setminus B_4(x_0).
\end{cases}
\]
Note that if $\eta_{x_0}(x)\neq 0$, then necessarily $x\in B_4(x_0)\cap N_1(X)$. Then there is some $x_i$, $i\in \{0,\cdots,m\}$, such that $|x-x_i|\le 1+\frac 14$. Recalling that $\mathrm{proj}_{x_0}$ is the orthogonal projection of $\mathbb{R}^n$ onto $x_0+\operatorname{span}\{x_i-x_0\}_{i=1,\cdots, m}$, we get that $|x-\operatorname{proj}_{x_0}(x)|\le 1+\frac 14$. But $\eta_{x_0}(x)\neq 0$ and $\operatorname{spt}\tilde{\eta}\subset B_{1/4}$ gives $|\operatorname{proj}_{x_0}(x)-x_0|<\frac 14$. So we have $|x-x_0|<\frac 32$. We have proven the statement that $\operatorname{spt}\eta_{x_0}\in B_{3/2}(x_0)$, and we have
\[
\eta_{x_0}=
\begin{cases}
	\tilde\eta\circ L_{x_0}&\mathrm{on}~B_{4}(x_0)\cap N_1(X),\\
	0&\mathrm{on}~ N_1(X)\setminus B_{3/2}(x_0).
\end{cases}
\]
From this we obtain the smoothness
\begin{equation}\label{eq:eta-regularity}
|\nabla \eta_{x_0}(x)|,\|\nabla^2 \eta_{x_0}(x)\|_{op}\le C,\quad \forall x\in N_1(X).
\end{equation}

For $i=1,\cdots, m$, the vectors $\nabla \psi(x) (x_i-x_0)$ live in $\mathbb{R}^d$. Let $V_{x_0}\le \mathbb{R}^d$ be the orthogonal complement of the span of $\{\nabla \psi(x) (x_i-x_0)\}_{i=1,\cdots,m}$, so that $\dim V_{x_0}\ge d-K^7+1\eqqcolon N$.

Take a probability space $(\Omega,\mathbb{P})$ where independent vectors $\vec{v}_{x_0}\in V_{x_0}$ are defined and are distributed according to the uniform surface measure of the unit sphere of $V_{x_0}$. Define the random map
\[
\phi \coloneqq \sum_{x_0\in N}\eta_{x_0}\vec{v}_{x_0}.
\]

We claim that the bounds \eqref{eq:deterministic} are satisfied deterministically, and the bound \eqref{eq:random} is satisfied with positive probability. This will prove the Lemma, by taking a realization of $\phi$ that satisfies \eqref{eq:deterministic} and \eqref{eq:random}.

First, we verify \eqref{eq:deterministic}. Let $x\in N_1(X)$. Since $\operatorname{spt}\eta_{x_0}\subset B_{3/2}(x_0)$, we have
\[
\phi(x)=\sum_{x_0\in N, |x_0-x|<3/2}\eta_{x_0}(x)\vec{v}_{x_0}.
\]
This is a finite sum with at most $\operatorname{card}(\{x_0\in N:|x_0-x|<3/2\})=\operatorname{card}(B_{3/2}(x)\cap N)\le K^6$ summands: indeed, $x\in N_1(X)$, so $B_{3/2}(x)$ is contained in a ball of radius $5/2$ centered at some point in $X$.
This verifies the first part of \eqref{eq:deterministic}.
Next, we write
\[
\nabla \phi(x)=\sum_{x_0\in N} \vec{v}_{x_0}\nabla \eta_{x_0}(x),
\]
where we interpret $\nabla \eta_{x_0}(x)$ as a $(1\times n)$ matrix and $\vec{v}_{x_0}$ as a $(d\times 1)$ matrix. Since $\operatorname{spt}\eta_{x_0}\subset B_{3/2}(x_0)$, we have the finite sum
\[
\nabla \phi(x)=\sum_{x_0\in N,|x_0-x|<3/2} \vec{v}_{x_0}\nabla \eta_{x_0}(x),
\]
with at most $K^6$ summands. Thus
\[
\|\nabla \phi(x)\|_F\le \sum_{x_0\in N,|x_0-x|<3/2} \|\vec{v}_{x_0}\nabla \eta_{x_0}(x)\|_F=\sum_{x_0\in N,|x_0-x|<3/2} |\nabla \eta_{x_0}(x)|\stackrel{\mathclap{\eqref{eq:eta-regularity}}}{\le} CK^6,
\]
proving the third statement of \eqref{eq:deterministic}. We also have
\begin{align*}
\|\nabla^2\phi(x)\|_{\mathbb{R}^n\times \mathbb{R}^n\to \mathbb{R}^d}&=\sup_{|u|,|w|\le 1}|\sum_{i,j=1}^n u_iw_j \partial_i\partial_j \phi(x)|=\sup_{|u|,|w|\le 1}\left|\sum_{x_0\in N,|x_0-x|<3/2}\sum_{i,j=1}^n \vec{v}_{x_0}u_iw_j\partial_i\partial_j \eta_{x_0}(x)\right|\\
&\le \sum_{x_0\in N,|x_0-x|<3/2}\sup_{|u|,|w|\le 1} \left|\sum_{i,j=1}^n u_iw_j \partial_i\partial_j \eta_{x_0}(x)\right|\stackrel{\mathclap{\eqref{eq:eta-regularity}}}{\le} CK^6,
\end{align*}
proving the last statement of \eqref{eq:deterministic}. Finally, we have
\[
|\operatorname{tr}(\nabla\psi(x)^T \nabla \phi(x))|\le \sum_{x_0\in N,|x_0-x|<3/2}|\operatorname{tr}(\nabla\psi(x)^T \vec{v}_{x_0}\nabla \eta_{x_0}(x))|.
\]
But since $\nabla \eta_{x_0}\in \operatorname{span}\{x_i-x_0\}_{i=1,\cdots,m}$, we have that $\nabla \psi(x_0)\nabla \eta_{x_0}(x)^T\in \operatorname{span}\{\nabla \psi(x) (x_i-x_0)\}_{i=1,\cdots,m}$ and is perpendicular to $\vec{v}_{x_0}\in V_{x_0}$. Therefore
\[
\operatorname{tr}(\nabla\psi(x_0)^T \vec{v}_{x_0}\nabla \eta_{x_0}(x))=\operatorname{tr}(\nabla \eta_{x_0}(x)\nabla\psi(x_0)^T \vec{v}_{x_0})=0,
\]
and we have
\begin{align*}
|\operatorname{tr}(\nabla\psi(x)^T \nabla \phi(x))|&\le \sum_{x_0\in N,|x_0-x|<3/2} |\operatorname{tr}((\nabla\psi(x)^T-\nabla\psi(x_0)^T) \vec{v}_{x_0}\nabla \eta_{x_0}(x))|\\
&\le \int_0^1 \sum_{x_0\in N,|x_0-x|<3/2} \left| \left(\sum_{j,k=1}^n \partial_j\partial_k \psi((1-t)x_0+tx) ((x)_k-(x_0)_k)\partial_j \eta_{x_0}(x)\right)\cdot \vec{v}_{x_0}\right|dt\\
&\stackrel{\mathclap{\eqref{eq:iter-2}}}{\le} \sum_{x_0\in N,|x_0-x|<3/2} \varepsilon_1 |x-x_0| |\nabla \eta_{x_0}(x)|\le \frac 32 C K^6 \varepsilon_1.
\end{align*}
This finishes the verification of the deterministic bounds \eqref{eq:deterministic}.

We now verify that \eqref{eq:random} holds with positive probability.
Take a $\frac{\varepsilon_0}{4M}(\le \frac 1{32})$-net $\tilde N$ of $X$. For all pairs $x,y\in \tilde{N}$ with
\[
\frac 12\le d(x,y)\le A+2,
\]
let $A_{x,y}$ denote the event that
\[
|(\psi+\phi)(x)-(\psi+\phi)(y)|\ge 2\varepsilon_0.
\]

Since
\[
\phi(x)=\sum_{x_0\in N,|x_0-x|<3/2} \eta_{x_0}(x)\vec{v}_{x_0},
\]
$A_{x,y}$ depends only on the random variables\footnote{We use the notation $x\wedge y \coloneqq \min\{x,y\}$ and $x\vee y\coloneqq\max\{x,y\}$.}
\[
\{\vec{v}_{x_0}:x_0\in N,|x_0-x|\wedge |x_0-y|<3/2\}.
\]
If we consider the dependency graph of the events $A_{x,y}$, two events $A_{x,y}$ and $A_{x',y'}$ are dependent only if $d(\{x,y\},\{x',y'\})<3$, so either
\[
|x-x'|\vee |x-y'|\le 2A \quad \mathrm{or}\quad |y-x'|\vee |y-y'|\le 2A.
\]
So the dependency graph has degree at most $2K^{1+\log_2 \frac{2A}{\varepsilon_0/4M}}-1$.

To estimate the probability of each $A_{x,y}$, choose an $x_0\in N$ with $|x-x_0|<\frac 18$. Clearly, $\eta_{x_0}(x)=1$. We claim that $\eta_{x_0}(y)=0$. Indeed, if $\eta_{x_0}(y)\neq 0$, then $y\in \operatorname{spt}\eta_{x_0}\subset B_{3/2}(x_0)$. So there is some $i\in \{1,\cdots, m\}$ ($m\le K^7-1$ as before) such that $|y-x_i|<\frac 18$, and so $|y-\operatorname{proj}_{x_0}(y)|<\frac 18$. But $\eta_{x_0}(y)\neq 0$ means that $|\operatorname{proj}_{x_0}(y)-x_0|<\frac 14$, so that $|y-x_0|< \frac 18+\frac 14$, and $|y-x|<\frac 12$, a contradiction. Therefore, we have the representation
\[
(\psi+\phi)(x)-(\psi+\phi)(y)=\vec{v}_{x_0}+\sum_{\tilde{x_0}\in N, |\tilde{x_0}-x|<3/2,\tilde{x_0}\neq x_0}\eta_{\tilde{x_0}}(x) \vec{v}_{\tilde{x_0}}-\phi(y) + \psi(x)-\psi(y),
\]
where all the terms occurring after $\vec{v}_{x_0}$ are independent of $\vec{v}_{x_0}$. The chance that this is less than $2\varepsilon_0$ is the area of the intersection of an ambient ball of radius at most $2\varepsilon_0$ in $V_{x_0}$ with the unit sphere $S_{V_{x_0}}$ of $V_{x_0}$, relative to the entire area of $S_{V_{x_0}}$. This is at most the area of the intersection of an ambient ball of radius at most $4\varepsilon_0$ centered at a point on $S_{V_{x_0}}$, which is at most the area of an intrinsic ball of radius $8\varepsilon_0$ centered at a point on $S_{V_{x_0}}$. By Bishop-Gromov volume comparison, this area is at most
\[
(8\varepsilon_0)^{N-1}\frac{\frac{1}{N-1} \frac{2\pi^{(N-1)/2}}{\Gamma((N-1)/2)}}{\frac{2\pi^{N/2}}{\Gamma(N/2)}}=(8\varepsilon_0)^{N-1}\frac{\Gamma(N/2)}{2\sqrt{\pi}\Gamma((N+1)/2)}\le (8\varepsilon_0)^{N-1}/2,
\]
where $V_{x_0}$ is of dimension $\ge N=d-K^7+1$. Thus $\mathbb{P}[A_{x,y}]\ge 1-(8\varepsilon_0)^{N-1}/2$.

By the Lov\'asz Local Lemma, the intersection of all the events $A_{x,y}$ will have positive probability if
\[
e\cdot K^{4+\log_2 \frac{MA}{\varepsilon_0}}\cdot (8\varepsilon_0)^{N-1}<1,
\]
which is true by \eqref{eq:dim-cond}.

Therefore there exists an $\omega\in \Omega$ such that all $A_{x,y}$'s hold. Let $p,q\in X$ with $1\le |p-q|\le A$. Choose $x,y\in \tilde{N}$ such that $|p-x|,|q-y|\le \frac{\varepsilon_0}{4M}$. Clearly $\frac 12\le |x-y|\le A+2$, so since event $A_{x,y}$ occurs, we have
\[
|(\psi+\phi)(x)-(\psi+\phi)(y)|\ge 2\varepsilon_0.
\]
On the other hand, by $\|\nabla \psi(x)\|_F\le M$ and the second and third parts of \eqref{eq:deterministic}, we have $\|\nabla (\psi+\phi)(x)\|_F\le 2M$ on $N_1(X)$. Since the straight line from $p$ to $x$ and from $q$ to $y$ is contained in $N_1(X)$, we have
\[
|(\psi+\phi)(p)-(\psi+\phi)(x)|,|(\psi+\phi)(q)-(\psi+\phi)(y)|\le 2M\cdot \frac{\varepsilon_0}{4M}=\frac{\varepsilon_0}{2}.
\]
This proves the desired bound $|(\psi+\phi)(p)-(\psi+\phi)(q)|\ge \varepsilon_0$.
\end{proof}

We now iterate Lemma \ref{lem:iterative} to prove Theorem \ref{thm:main}.
\begin{proof}[Proof of Theorem \ref{thm:main}]
If $\varepsilon\in [\frac{1}{K^{10}},\frac 12)$, the theorem follows from Theorem \ref{thm:naor-neiman} with $\delta=1$. So assume $\varepsilon<\frac{1}{K^{10}}$.
	
Take a universal constant $C_1>C$ such that with
\[
A=\frac{100CK^{6}}{\varepsilon^\theta},\quad M=\frac{C_1K^6}{\varepsilon^{1/2}},\quad \varepsilon_0=\frac{\varepsilon^\theta}{8},\quad \varepsilon_1=\frac{1}{100},
\]
we have
\[
M^2+3C^2K^{12}\le M^2A^{2\varepsilon}.
\]
Then condition \eqref{eq:dim-cond} becomes $d-K^7=\Omega(\frac{\log K}{\theta})$.

Recall that $X$ is finite and $\operatorname{diam}X<1$. Let's say $\min_{x,y\in X,~x\neq y}|x-y|\ge A^{-s}$ for an integer $s>0$. Consider the doubling set $AX\subset \mathbb{R}^n$. Taking $\psi=0$ in Lemma \ref{lem:iterative}, we obtain $\phi_1:N_1(AX)\to \mathbb{R}^d$ such that
\[
\|\nabla \phi_1(x)\|_F \le CK^6, \quad \|\nabla^2 \phi_1(x)\|_{\mathbb{R}^n\times \mathbb{R}^n \to \mathbb{R}^d}\le 2CK^6,\qquad x\in N_1(AX)
\]
and
\[
|\phi_1(p)-\phi_1(q)|\ge \frac{\varepsilon^\theta}{8} \quad \mathrm{whenever}~p,q\in AX~\mathrm{with}~1\le |p-q|\le A.
\]

Denoting by $\delta_\lambda:\mathbb{R}^n\to \mathbb{R}^n$ the map $x\mapsto \lambda x$, we define $\psi_1:N_A(A^2X)\to \mathbb{R}^d$ by $\psi_1\coloneqq A^{1-\varepsilon}\phi_1\circ \delta_{1/A}$. This satisfies
\[
\|\nabla \psi_1(x)\|_F\le CK^6A^{-\varepsilon}\le M,\quad \|\nabla^2 \psi_1(x)\|_{\mathbb{R}^n\times \mathbb{R}^n\to \mathbb{R}^d}\le 2CK^4A^{-1-\varepsilon}\le \varepsilon_1,\quad x\in N_A(A^2X)
\]
so again by Lemma \ref{lem:iterative} there exists $\phi_2:N_1(A^2X)\to \mathbb{R}^d$ such that
\[
\|\nabla (\psi_1+\phi_2)(x)\|_F\le \sqrt{M^2+3CK^{12}}\le MA^\varepsilon,\quad \|\nabla^2(\psi_1+\phi_2)(x)\|_{\mathbb{R}^n\times \mathbb{R}^n\to \mathbb{R}^d}\le \varepsilon_1+CK^6\le 2CK^6,\qquad x\in N_1(A^2X),
\]
and
\[
|(\psi_1+\phi_2)(x)-(\psi_1+\phi_2)(y)|\ge \frac{\varepsilon^\theta}{8}\quad \mathrm{whenever}~p,q\in A^2X \mathrm{~with~}1\le |p-q|\le A.
\]

Inductively, we find $\phi_r:N_1(A^rX)\to \mathbb{R}^d$, $r=1,\cdots, s$, so that for each $r=0,\cdots, s-1$, the map $\psi_r:N_A(A^{r+1}X)\to \mathbb{R}^d$ given by
\[
\psi_r\coloneqq \sum_{i=1}^rA^{(r+1-i)(1-\varepsilon)}\phi_i \circ \delta_{A^{i-r-1}}
\]
satisfies
\[
\|\nabla \psi_r(x)\|_F\le M,\quad \|\nabla^2 \psi_r(x)\|_{\mathbb{R}^n\times \mathbb{R}^n\to \mathbb{R}^d}\le \varepsilon_1 \qquad \forall x\in N_A(A^{r+1}X)
\]
with
\[
|\phi_{r+1}(x)|\le K^6,\quad \|\nabla(\psi_r+\phi_{r+1})(x)\|_F\le MA^\varepsilon,\quad \|\nabla^2 (\psi_r+\phi_{r+1})(x)\|_{\mathbb{R}^n\times \mathbb{R}^n\to \mathbb{R}^d}\le \varepsilon_1,\qquad x\in N_1(A^{r+1}X).
\]
and
\[
|(\psi_r+\phi_{r+1})(p)-(\psi_r+\phi_{r+1})(q)|\ge \frac{\varepsilon^\theta}{8} \quad \mathrm{whenever}~p,q\in A^{r+1}X~\mathrm{with}~1\le |p-q|\le A.
\]

Finally, define the map $f:X\to \mathbb{R}^d$ by
\[
f\coloneqq\sum_{i=1}^sA^{-i(1-\varepsilon)}\phi_i\circ \delta_{A^i}.
\]
Let $p,q\in X$. Then there exists some $r=0,\cdots, s-1$ so that
\[
A^{-r-1}\le |p-q|\le A^{-r}.
\]
Then
\begin{equation}\label{eq:low-high-decomp}
A^{(r+1)(1-\varepsilon)}f\circ \delta_{A^{-r-1}}=\psi_r+\phi_{r+1}+\sum_{i=r+2}^s A^{(r+1-i)(1-\varepsilon)}\phi_i\circ \delta_{A^{i-r-1}}
\end{equation}
Since $A^{r+1}p,A^{r+1}q\in A^{r+1}X$ and $|A^{r+1}p-A^{r+1}q|\le A$, the straight line between them lies in $N_A(A^{r+1}X)$. Therefore
\[
|\psi_r(A^{r+1}p)-\psi_r(A^{r+1}q)|\le M |A^{r+1}p-A^{r+1}q|=A^{r+1}M|p-q|.
\]
On the other hand,
\[
|\phi_{r+1}(A^{r+1}p)-\phi_{r+1}(A^{r+1}q)|\le |\phi_{r+1}(A^{r+1}p)|+|\phi_{r+1}(A^{r+1}q)|\le 2K^6
\]
and
\[
|\sum_{i=r+2}^s A^{(r+1-i)(1-\varepsilon)}\phi_i\circ \delta_{A^{i-r-1}}(p)|,|\sum_{i=r+2}^s A^{(r+1-i)(1-\varepsilon)}\phi_i\circ \delta_{A^{i-r-1}}(q)|\le \sum_{i=r+2}^s K^6 A^{(r+1-i)(1-\varepsilon)}\le K^6/2
\]
so that from \eqref{eq:low-high-decomp},
\[
|f(p)-f(q)|\le A^{-(r+1)(1-\varepsilon)}\left(A^{r+1}M|p-q|+3K^6\right)\le 2A^{(r+1)\varepsilon}|p-q|M\le 2A^\varepsilon M |p-q|^{1-\varepsilon}<C\frac{K^{12}}{\varepsilon^{1/2}}|p-q|^{1-\varepsilon}.
\]

In the other direction, we have
\[
|(\psi_r+\phi_{r+1})(A^{r+1}p)-(\psi_r+\phi_{r+1})(A^{r+1}q)|\ge \frac{\varepsilon^\theta}{8}
\]
and 
\[
|\sum_{i=r+2}^s A^{(r+1-i)(1-\varepsilon)}\phi_i\circ \delta_{A^{i-r-1}}(p)|,|\sum_{i=r+2}^s A^{(r+1-i)(1-\varepsilon)}\phi_i\circ \delta_{A^{i-r-1}}(q)|\le \sum_{i=r+2}^s K^6 A^{(r+1-i)(1-\varepsilon)}\le 2 K^6A^{-1+\varepsilon}<\frac{\varepsilon^\theta}{100}
\]
so that from \eqref{eq:low-high-decomp},
\[
|f(p)-f(q)|\ge A^{-(r+1)(1-\varepsilon)}\frac{\varepsilon^\theta}{16}\ge A^{-1+\varepsilon}\frac{\varepsilon^\theta}{16}|p-q|^{1-\varepsilon}>\frac{\varepsilon^{2\theta}}{CK^6}|p-q|^{1-\varepsilon}.
\]
\end{proof}
\bibliographystyle{myalpha}
\bibliography{main}

\end{document}